\documentclass[11pt]{article}
\usepackage[margin=1in]{geometry}
\usepackage[T1]{fontenc}
\usepackage{lmodern}
\usepackage{amsmath,amssymb,amsthm}
\usepackage[hidelinks]{hyperref}
\hypersetup{pdftitle={An inequality for equilibrium measures and the strong Eshelby conjecture for inclusions that do not rotate},pdfauthor={Hesam Mortazavi}}

\newcommand{\RR}{\mathbb{R}}
\newcommand{\OO}{\Omega}
\newcommand{\dd}{\,\mathrm{d}}
\newcommand{\tr}{\operatorname{tr}}
\newcommand{\dv}{\operatorname{div}}
\newcommand{\curl}{\operatorname{curl}}
\newcommand{\supp}{\operatorname{supp}}

\newtheorem{theorem}{Theorem}[section]
\newtheorem{lemma}[theorem]{Lemma}
\newtheorem{proposition}[theorem]{Proposition}
\theoremstyle{remark}
\newtheorem{remark}[theorem]{Remark}
\numberwithin{equation}{section}
\title{An inequality for equilibrium measures and the strong Eshelby conjecture for inclusions that do not rotate}
\author{Hesam Mortazavi\\[3pt]
{\normalsize University of Washington}\\
{\normalsize\texttt{hesamm93@uw.edu}}}
\date{Preprint, version of 29 December 2026}

\begin{document}
\maketitle

\begin{abstract}
An ellipsoidal inclusion in an infinite isotropic elastic solid that undergoes a uniform transformation strain is uniformly strained. The strong Eshelby conjecture asserts that no other bounded connected inclusion has this property, even for a single nonzero transformation strain. It is known when the principal transformation strains are all equal or all different. We consider the remaining case of two equal principal values $\alpha$ and a third value $\beta\ne\alpha$, and write $\nu$ for Poisson's ratio. By a recent result of Song the conjecture holds if $\beta=0$ or $\alpha/\beta\ge(1-2\nu)/3$. We prove it for $\beta\ne0$ and $\alpha/\beta\le-\nu$ under the additional hypothesis that the inclusion does not rotate: a bounded connected open inclusion with uniform strain and zero rotation is an ellipsoid. No regularity of the boundary is assumed, and the conclusion holds up to a set of measure zero. For a uniformly strained inclusion the hypothesis is equivalent to a geometric one: the direction of the simple principal value is a principal direction of the inertia tensor of the inclusion. The range $\alpha/\beta\le-\nu$ contains all volume-preserving transformation strains with two equal principal values. The main tool is a sharp inequality for the second moments of the equilibrium measure of a compact set in $\RR^n$, $n\ge3$, in which equality characterizes ellipsoids. It is applied to a compact set in $\RR^5$ whose equilibrium potential is given by the elastic field. For $\beta\ne0$ and $\alpha/\beta\le-\nu$ the general case, in which the inclusion may rotate, remains open, and so does the general problem for $-\nu<\alpha/\beta<(1-2\nu)/3$.
\end{abstract}

\section{Introduction}

\subsection{The problem}

Let a bounded region $\OO$ of an infinite, homogeneous and isotropic linearly elastic solid undergo a uniform stress-free transformation strain $\varepsilon^*$. The surrounding material constrains the transformation, and the displacement $u$ of the solid solves
\begin{equation}\label{eq:elast}
 \dv\,\mathbb C\big(e(u)-\varepsilon^*\chi_\OO\big)=0\quad\hbox{in }\RR^3,\qquad u(x)\to0\quad\hbox{as }|x|\to\infty .
\end{equation}
Here $e(u)=\frac12(\nabla u+\nabla u^T)$ is the strain, $\chi_\OO$ is the characteristic function of $\OO$, and $\mathbb C\varepsilon=2G\big(\varepsilon+\frac{\nu}{1-2\nu}(\tr\varepsilon)I\big)$ is the tensor of elastic moduli with shear modulus $G>0$ and Poisson's ratio $\nu\in(-1,\frac12)$. Eshelby~\cite{Eshelby57} showed that if $\OO$ is an ellipsoid, then the strain $e(u)$ is uniform in $\OO$ for every $\varepsilon^*$, and he conjectured that among closed surfaces the ellipsoid alone has this property~\cite{Eshelby61}. The conjecture has been read in two ways. In its weak form uniformity is required for all $\varepsilon^*$; this was proved, for domains with Lipschitz boundary, by Kang and Milton~\cite{KM} and by Liu~\cite{Liu}. The strong form asks for the same conclusion from a single nonzero $\varepsilon^*$. In two dimensions it goes back to Sendeckyj~\cite{Sendeckyj}. In three dimensions it is known when the principal values of $\varepsilon^*$ are all equal or all different. In both cases uniformity of the strain implies that the Newtonian potential of $\OO$ is a quadratic polynomial in $\OO$, and then $\OO$ is an ellipsoid by a theorem of Dive~\cite{Dive} and Nikliborc~\cite{Nikliborc}; see Ammari et al.~\cite{Ammari}, where the result is stated for simply connected Lipschitz domains and for an inhomogeneity under a uniform load at infinity, and the review~\cite{Kang}.

The case that remains is that of two equal principal values. In suitable coordinates
\begin{equation}\label{eq:strain}
 \varepsilon^*=\alpha\,(e_1\otimes e_1+e_2\otimes e_2)+\beta\,e_3\otimes e_3,\qquad \alpha\ne\beta .
\end{equation}
We shall see in Section~\ref{sec:two} that the transformation strain and the elastic constants enter the question only through the number
\begin{equation}\label{eq:c}
 c=\frac{2(\alpha+\nu\beta)}{\beta-\alpha}.
\end{equation}
If $s_1=s_2$ and $s_3$ denote the principal values of the eigenstress $\mathbb C\varepsilon^*$, then $c=2(1-2\nu)s_1/(s_3-s_1)$. Thus $c=0$ corresponds to a uniaxial eigenstress, and $c=-2$ to $\beta=0$.

Several partial results are available for the strains \eqref{eq:strain}. Yuan, Huang and Wang~\cite{Yuan} obtained constrained versions of the conjecture, in which the uniform strain is required for two elasticity tensors at once, or is assumed to be the strain induced in an ellipsoid containing the inclusion, for eigenstresses with principal values of one sign and elastic constants tied to them. The other contributions are recent, and to our knowledge they have not yet appeared in refereed journals; we refer to the versions specified in the bibliography. Zhang and Cui~\cite{ZC} proved local rigidity, with stability estimates, for small perturbations of spheroids whose axis is $e_3$ and of generic ellipsoids, and of all ellipsoids when $c=0$. Qian~\cite{Qian} proved for $c\le-2$ and for $c\ge1$ that a Lipschitz inclusion whose interior displacement gradient coincides with that of some ellipsoid is a homothetic copy of this ellipsoid, and obtained related results for $c\le0$ and $c\ge2$ under matching or symmetry assumptions. Song~\cite{Song} removed the comparison ellipsoid and proved the strong conjecture for $c\le-2$ and for $c\ge1$. Ma~\cite{Ma} showed for connected Lipschitz inclusions and all $c$ that every line parallel to $e_3$ meets $\OO$ in an interval or not at all, and that $\OO$ is symmetric in a plane orthogonal to $e_3$ if and only if $e_3$ is a principal direction of its inertia tensor. Table~\ref{tab:ranges} lists the ranges of $c$ in terms of $\alpha$ and $\beta$.

\begin{table}[ht]
\centering
\begin{tabular}{llp{6.1cm}}
\hline
range of $c$ & condition on $\alpha$, $\beta$ & inclusions with uniform strain\\
\hline
$c\le-2$ & $\beta=0$ or $\alpha/\beta>1$ & ellipsoids only \cite{Song}\\
$-2<c\le0$ & $\beta\ne0$ and $\alpha/\beta\le-\nu$ & ellipsoids only, if the inclusion does not rotate (Theorem~\ref{thm:main}); otherwise open in general\\
$0<c<1$ & $\beta\ne0$ and $-\nu<\alpha/\beta<(1-2\nu)/3$ & open in general\\
$c\ge1$ & $\beta\ne0$ and $(1-2\nu)/3\le\alpha/\beta<1$ & ellipsoids only \cite{Song}\\
\hline
\end{tabular}
\caption{The strong Eshelby conjecture for connected inclusions and the transformation strains \eqref{eq:strain}. The second column follows from \eqref{eq:c} and $-1<\nu<\frac12$. ``Ellipsoids only'' is meant up to sets of measure zero, as in Theorem~\ref{thm:main}.}\label{tab:ranges}
\end{table}

\subsection{Results}

\begin{theorem}\label{thm:main}
Let $\OO\subset\RR^3$ be a nonempty bounded connected open set, and suppose that the strain $e(u)$ of the solution $u$ of \eqref{eq:elast} for the transformation strain \eqref{eq:strain} is uniform in $\OO$. Suppose further that one of the following two conditions holds.
\begin{itemize}
\item[\rm(a)] $c\le-2$ or $c\ge1$.
\item[\rm(b)] $-2<c\le0$, and either the inclusion does not rotate, that is, $\curl u=0$ in $\OO$, or $e_3$ is a principal direction of the inertia tensor of $\OO$ with respect to its centroid.
\end{itemize}
Then $\OO$ is an ellipsoid up to a set of measure zero: there is an open ellipsoid $E$ such that $\OO\subset E$ and $|E\setminus\OO|=0$. If $\OO$ is the interior of its closure, then $\OO=E$. In case {\rm(b)} the direction $e_3$ is a principal direction of $E$.
\end{theorem}

Here $|\cdot|$ denotes Lebesgue measure. No regularity of the boundary of $\OO$ is assumed, and this is the reason for the exceptional set of measure zero: a point removed from an ellipsoid changes neither the potentials nor the strain. For short we say that $\OO$ is an ellipsoid when the conclusion of Theorem~\ref{thm:main} holds.

Part~(a) is the theorem of Song~\cite[Theorem~1]{Song}, whose parameter is $c/2$. We include it because it follows in a few lines from an identity for $c$ that is needed for part~(b), see Lemma~\ref{lem:load}, and because this proof applies to measurable sets. What is new in Theorem~\ref{thm:main} is part~(b).

For a uniform strain the displacement is affine in $\OO$, and its rotation $\frac12\curl u$ is a constant vector, which for the strains \eqref{eq:strain} is always orthogonal to $e_3$ (Lemma~\ref{lem:equations}). The two hypotheses in (b) are equivalent for inclusions with uniform strain (Lemma~\ref{lem:refl}); the second one is purely geometric. It is satisfied, for instance, if $\OO$ is symmetric in a plane orthogonal to $e_3$, or invariant under the rotation by the angle $\pi$ about a line parallel to $e_3$. Among the strains \eqref{eq:strain} with $\beta\ne0$, the condition $-2<c\le0$ singles out those with $\alpha/\beta\le-\nu$. This range contains the volume-preserving strains $\beta=-2\alpha$, for which $c=-\frac23(1-2\nu)$, and it ends at the uniaxial eigenstress $c=0$. Qian~\cite[Corollary~3B]{Qian} obtained a spheroid for $c\le0$ and Lipschitz domains under conditions that force rotational symmetry about an axis parallel to $e_3$, provided that the closure of $\OO$ meets this axis. In Theorem~\ref{thm:main}(b) no rotational symmetry is assumed and the ellipsoid may have three different axes.

In general the conjecture remains open for $0<c<1$, and for inclusions that rotate when $-2<c\le0$; the results available in these cases are local or require additional hypotheses. We comment on both in Section~\ref{sec:remarks}.

The proof of part (b) rests on an inequality for equilibrium measures which may be of independent interest. Let $K\subset\RR^n$, $n\ge3$, be a compact set of positive Newtonian capacity. Its equilibrium measure $\mu$ is the probability measure on $K$ whose potential $\int|x-y|^{2-n}\dd\mu(y)$ is equal to a constant on $K$, except on a set of capacity zero, and is nowhere larger than this constant. It exists and is unique, see Section~\ref{sec:cap}. It is also the unique probability measure on $K$ with the smallest energy $\iint|x-y|^{2-n}\dd\mu(x)\dd\mu(y)$~\cite[Chapter~II]{Landkof}; this characterization is not used below.

\begin{theorem}\label{thm:cap}
Let $K\subset\RR^n$, $n\ge3$, be a compact set of positive capacity with equilibrium measure $\mu$. Let $b=\int x\dd\mu$ be the barycenter of $\mu$ and $\Sigma=\int(x-b)\otimes(x-b)\dd\mu$ its covariance matrix, and suppose that $\Sigma$ is invertible. Then
\begin{equation}\label{eq:capineq}
 \iint (x-y)^T\Sigma^{-1}(x-y)\,|x-y|^{2-n}\dd\mu(x)\dd\mu(y)\ \le\ 4\iint|x-y|^{2-n}\dd\mu(x)\dd\mu(y).
\end{equation}
Equality holds if and only if $\mu$ is the equilibrium measure of a closed solid ellipsoid $E$. In this case $E=\{x:(x-b)^T\Sigma^{-1}(x-b)\le n\}$, the boundary of $E$ is contained in $K$, and $K\setminus E$ has capacity zero.
\end{theorem}

Without the weight $|x-y|^{2-n}$ the mean value of $(x-y)^T\Sigma^{-1}(x-y)$ with respect to $\mu\otimes\mu$ equals $2n$ for every probability measure with covariance $\Sigma$. The inequality \eqref{eq:capineq} is invariant under similarities, the class of sets with equality is invariant under affine maps, and there is no constraint on $K$. If $n=3$ and $\Sigma$ is a multiple of the identity, then \eqref{eq:capineq} says that the mean distance of two independent points with distribution $\mu$ is at most $\frac43\int|x-b|^2\dd\mu$ divided by the capacity of $K$, normalized as the reciprocal of the minimal energy. Moments of equilibrium measures were studied by Clark and Laugesen~\cite{CL}, who showed that $\int|x|^q\dd\mu$, $q>0$, is minimal for a centered ball among the subsets of $\RR^3$ of given capacity, with analogous results in higher dimensions; their inequalities and \eqref{eq:capineq} do not seem to imply each other. Our proof of Theorem~\ref{thm:cap} uses a quantity that is monotone along the level sets of the equilibrium potential. Monotone quantities of this kind were introduced by Agostiniani and Mazzieri~\cite{AM}, who used them to prove a quantitative version of the Willmore inequality. The quantity used here is built from first and second moments, and it is constant exactly for ellipsoids. The proof also gives an exact formula for the difference of the two sides of \eqref{eq:capineq}, see \eqref{eq:deficit}.

\subsection{Outline of the proof}

By a computation with Kelvin's fundamental solution, uniform strain in $\OO$ is equivalent to two equations for the Newtonian potential $\phi$ and the biharmonic potential $\psi$ of $\OO$ (Section~\ref{sec:two}). The first equation says that $\partial_3\phi$ is an affine function in $\OO$; it does not involve $c$. The second one says that $\partial_{33}\psi-c\phi$ is a quadratic polynomial in $\OO$. Both make sense for measurable sets, and from Section~\ref{sec:mono} on we work in this generality.

In Section~\ref{sec:mono} we show that the first equation makes $\partial_3\phi$, corrected by a linear function, monotone along all lines parallel to $e_3$, and that an inclusion that does not rotate is symmetric in a plane orthogonal to $e_3$. Section~\ref{sec:cap} contains the proof of Theorem~\ref{thm:cap}. In Section~\ref{sec:five} the monotonicity and the symmetry are used to show that the function $\partial_3\phi(x',|y|)/|y|$ of $(x',y)\in\RR^2\times\RR^3$ is, up to a constant factor, the equilibrium potential of a compact set in $\RR^5$. The inequality \eqref{eq:capineq} for this set becomes the inequality $J\ge0$ for an integral $J$ over $\OO\times\OO$ (Proposition~\ref{prop:lift}). Finally, in Section~\ref{sec:chords}, we introduce a function $d\ge0$ on the sphere that measures the deviation of $\OO$ from an ellipsoid by means of its chords, and we show that the parameter of an inclusion with uniform strain satisfies $c\int d=\frac12J$. For $c<0$ and $J\ge0$ this forces $d=0$, and for $c=0$ it forces $J=0$, the case of equality in Theorem~\ref{thm:cap}.

The first two steps of Section~\ref{sec:mono}, the monotonicity and the reflection inequality, are also contained in the note of Ma~\cite{Ma} for connected Lipschitz domains; see Remark~\ref{rem:ma}. Sets that satisfy the first equation without being ellipsoids were constructed by Liu~\cite{Liu}; see Section~\ref{sec:remarks}.

\section{Reduction to two scalar equations}\label{sec:two}

Points of $\RR^3$ are written $x=(x',z)$ with $x'=(x_1,x_2)$ and $z=x_3$. For a bounded measurable set $A\subset\RR^3$ let
\begin{equation}\label{eq:potentials}
 \phi_A(x)=\int_A\frac{\dd y}{|x-y|},\qquad \psi_A(x)=\int_A|x-y|\dd y,\qquad \sigma_A=\partial_{33}\psi_A .
\end{equation}
Then $\Delta\phi_A=-4\pi\chi_A$ and $\Delta\psi_A=2\phi_A$ in the sense of distributions. By the Calder\'on--Zygmund inequality the second derivatives of $\phi_A$ and the fourth derivatives of $\psi_A$ belong to $L^p_{\rm loc}(\RR^3)$ for every $p<\infty$. Hence $\phi_A$ and $\sigma_A$ belong to $W^{2,p}_{\rm loc}(\RR^3)$ for all $p<\infty$, and their first derivatives are continuous. We omit the index $A$ when the set is clear from the context. The following property of Sobolev functions will be used several times~\cite[Lemma~7.7]{GT}: if $f\in W^{1,1}_{\rm loc}$ vanishes almost everywhere on a measurable set, then $\nabla f=0$ almost everywhere on this set.

\begin{lemma}\label{lem:equations}
Let $\OO\subset\RR^3$ be a nonempty bounded connected open set, let $\varepsilon^*$ and $c$ be given by \eqref{eq:strain} and \eqref{eq:c}, and let $\phi=\phi_\OO$ and $\sigma=\sigma_\OO$. The solution of \eqref{eq:elast} is
\begin{equation}\label{eq:u}
 u=\frac{\beta-\alpha}{8\pi(1-\nu)}\Big(\nabla(\sigma-c\phi)-4(1-\nu)\,\partial_3\phi\;e_3\Big).
\end{equation}
The strain $e(u)$ is uniform in $\OO$ if and only if there are an affine function $a$ and a polynomial $p$ of degree at most two such that
\begin{equation}\label{eq:two}
 \partial_3\phi=a\qquad\hbox{and}\qquad \sigma-c\phi=p\qquad\hbox{in }\OO .
\end{equation}
In this case $\curl u$ is constant in $\OO$ and orthogonal to $e_3$, and $\curl u=0$ in $\OO$ if and only if $\partial_1a=\partial_2a=0$.
\end{lemma}

\begin{proof}
Put $k=2G(\beta-\alpha)$. From the definition of $\mathbb C$ and from \eqref{eq:c},
\[
 \mathbb C\varepsilon^*=k_1I+k\,e_3\otimes e_3\qquad\hbox{with}\qquad k_1=\frac{2G(\alpha+\nu\beta)}{1-2\nu}=\frac{ck}{2(1-2\nu)} .
\]
The equation in \eqref{eq:elast} states that $u$ is the displacement produced in the homogeneous solid by the body force $-\dv(\chi_\OO\mathbb C\varepsilon^*)$. The solution that vanishes at infinity is the convolution of this force with Kelvin's fundamental solution
\[
 \frac{\delta_{ij}}{4\pi G|x|}-\frac{\partial_{ij}|x|}{16\pi G(1-\nu)} ;
\]
it is the only solution in $W^{1,2}_{\rm loc}$ that tends to zero at infinity, because a solution of the homogeneous equations with this property vanishes by Liouville's theorem. Using $\Delta\psi=2\phi$ we obtain for the $i$-th component
\[
 u_i=-\frac{(1-2\nu)k_1}{8\pi G(1-\nu)}\,\partial_i\phi-\frac{k}{4\pi G}\,\delta_{i3}\,\partial_3\phi+\frac{k}{16\pi G(1-\nu)}\,\partial_i\sigma ,
\]
which is \eqref{eq:u}. Let $\widetilde u=\nabla(\sigma-c\phi)-4(1-\nu)\partial_3\phi\,e_3$. From $\Delta\sigma=2\partial_{33}\phi$ and $\Delta\phi=-4\pi$ in $\OO$ we get
\begin{equation}\label{eq:curldiv}
 \curl\widetilde u=4(1-\nu)\,\big(-\partial_{23}\phi,\ \partial_{13}\phi,\ 0\big),\qquad
 \dv\widetilde u=-2(1-2\nu)\,\partial_{33}\phi+4\pi c\qquad\hbox{in }\OO .
\end{equation}

Suppose that $e(u)$ is uniform in $\OO$. Since $\partial_{jk}u_i=\partial_je_{ik}(u)+\partial_ke_{ij}(u)-\partial_ie_{jk}(u)$, all second derivatives of $u$ vanish in $\OO$, and $\widetilde u$ is affine on the connected set $\OO$. By \eqref{eq:curldiv} the three derivatives $\partial_{i3}\phi$ are then constant in $\OO$, because $\nu\ne1$ and $\nu\ne\frac12$. So $\partial_3\phi$ coincides in $\OO$ with an affine function $a$. Now $\nabla(\sigma-c\phi)=\widetilde u+4(1-\nu)a\,e_3$ is affine in $\OO$, and therefore $\sigma-c\phi$ is a polynomial of degree at most two in $\OO$. Conversely, \eqref{eq:two} makes $\widetilde u=\nabla p-4(1-\nu)a\,e_3$ affine in $\OO$. The assertions about $\curl u$ follow from the first formula in \eqref{eq:curldiv}.
\end{proof}

By Lemma~\ref{lem:equations} the transformation strain and the elastic constants enter only through $c$. The two equations \eqref{eq:two} make sense for sets that are merely measurable. Let $A\subset\RR^3$ be a bounded measurable set with $|A|>0$. We say that $A$ satisfies the \emph{first equation} if $\partial_3\phi_A$ coincides almost everywhere on $A$ with an affine function $a$, and that $A$ satisfies the \emph{second equation with parameter $c$} if $\sigma_A-c\phi_A$ coincides almost everywhere on $A$ with a polynomial $p$ of degree at most two. Both properties are invariant under translations, and we place the centroid of $A$ at the origin, $\int_Ax\dd x=0$. Since
\[
 \int_A\partial_3\phi\dd x=\int_A\!\int_A\partial_3\frac1{|x-y|}\dd y\dd x=0
\]
by antisymmetry of the kernel, the affine function $a$ has mean zero on $A$, and the first equation takes the form
\begin{equation}\label{eq:first}
 \partial_3\phi=g\cdot x\quad\hbox{almost everywhere on }A,\qquad g\in\RR^3 .
\end{equation}
We put
\[
 \kappa=-g_3,\qquad M=\int_Ax\otimes x\dd x .
\]
The matrix $M$ is positive definite. The inertia tensor of $A$ with respect to its centroid is $(\tr M)I-M$, so $e_3$ is one of its principal directions if and only if $M_{13}=M_{23}=0$. We say that $A$ \emph{is an ellipsoid} if it differs from a solid ellipsoid by a set of measure zero.

\begin{theorem}\label{thm:sets}
Let $A\subset\RR^3$ be a bounded measurable set with $|A|>0$ and centroid at the origin. Suppose that $A$ satisfies the first equation \eqref{eq:first} and the second equation with parameter $c$.
\begin{itemize}
\item[\rm(a)] If $c\le-2$ or $c\ge1$, then $A$ is an ellipsoid.
\item[\rm(b)] If $c\le0$, and if $g_1=g_2=0$ or $M_{13}=M_{23}=0$, then $A$ is an ellipsoid which is symmetric in the plane $z=0$.
\end{itemize}
\end{theorem}

Theorem~\ref{thm:sets} is proved in Section~\ref{sec:chords}. It contains Theorem~\ref{thm:main}. Indeed, let $\OO$ be as in Theorem~\ref{thm:main}, translated so that its centroid is the origin. By Lemma~\ref{lem:equations} the set $A=\OO$ satisfies both equations, and $\curl u=0$ in $\OO$ means $g_1=g_2=0$. So $\OO$ differs from an open solid ellipsoid $E$ by a null set, and in case (b) the ellipsoid is symmetric in a plane orthogonal to $e_3$, so that $e_3$ is one of its principal directions. The open set $\OO\setminus\overline E$ has measure zero and is therefore empty. If a point of $\partial E$ belonged to $\OO$, then a ball about this point would be contained in $\OO$, and the part of this ball outside $\overline E$ would have positive measure. Hence $\OO\subset E$ and $|E\setminus\OO|=0$. If $\OO$ is the interior of its closure, then $\OO=E$, because $\OO$ is dense in $E$.

\begin{remark}\label{rem:components}
Connectedness plays no role in Theorem~\ref{thm:sets}, but the same functions $a$ and $p$ are required on all of $A$. If an open set $\OO$ has several components, a uniform strain in $\OO$ only gives \eqref{eq:two} on each component, and the functions $a$ and $p$ may be different on different components. This cannot be neglected in general: for a dilatational transformation strain, which is excluded in \eqref{eq:strain}, Liu~\cite[Theorem~1.4]{Liu} constructed inclusions with several components, different from ellipsoids, in which the strain is uniform. We do not know whether such examples exist for the strains \eqref{eq:strain}.
\end{remark}

\section{Monotonicity along the axis and reflection symmetry}\label{sec:mono}

In this section $A$ is a bounded measurable set with $|A|>0$ and centroid at the origin which satisfies the first equation \eqref{eq:first}. The second equation is not used.

\begin{lemma}\label{lem:mono}
We have $\kappa>0$, and the function $v=\partial_3\phi-g\cdot x$ is nondecreasing in $z$ on every line parallel to $e_3$.
\end{lemma}

\begin{proof}
The function $v$ is continuous, belongs to $W^{1,p}_{\rm loc}$ for every $p<\infty$, and satisfies $\Delta v=-4\pi\,\partial_3\chi_A$. It vanishes almost everywhere on $A$, hence so does $\nabla v$. In particular $\partial_{33}\phi=g_3=-\kappa$ almost everywhere on $A$, and Plancherel's theorem gives
\[
 \kappa|A|=-\int_A\partial_{33}\phi\dd x=\frac1{(2\pi)^3}\int_{\RR^3}\frac{4\pi\xi_3^2}{|\xi|^2}\,|\widehat{\chi_A}(\xi)|^2\dd\xi>0 .
\]

Fix $h>0$ and let
\[
 f_h(x)=v(x+he_3)-v(x)=\partial_3\phi(x+he_3)-\partial_3\phi(x)+\kappa h .
\]
The second derivatives of $\phi$ are $O(|x|^{-3})$ at infinity, so $f_h=\kappa h+O(h|x|^{-3})$ as $|x|\to\infty$, uniformly for $h$ in bounded sets. Hence, for every $H>0$, the negative parts $f_h^-=\max(-f_h,0)$ with $0<h\le H$ vanish outside one ball. The function $f_h^-$ belongs to $W^{1,2}(\RR^3)$ and can be used as a test function in the equation
\[
 -\Delta f_h=4\pi\,\partial_3\big(\chi_A(\cdot+he_3)-\chi_A\big).
\]
Since $\nabla f_h\cdot\nabla f_h^-=-|\nabla f_h^-|^2$ almost everywhere, this gives
\begin{equation}\label{eq:test}
 \int|\nabla f_h^-|^2\dd x=4\pi\int\big(\chi_A(x+he_3)-\chi_A(x)\big)\,\partial_3f_h^-(x)\dd x .
\end{equation}
To evaluate the right-hand side we write $v^\pm=\max(\pm v,0)$ and recall that $\nabla f^-=-\chi_{\{f<0\}}\nabla f$ for Sobolev functions~\cite[Lemma~7.6]{GT}. For almost every $x$ with $x+he_3\in A$ we have $v(x+he_3)=0$ and $\nabla v(x+he_3)=0$. At such a point $f_h=-v$ and $\nabla f_h=-\nabla v$, hence $\partial_3f_h^-=\partial_3v^+$. In the same way, for almost every $x\in A$ we have $f_h(x)=v(x+he_3)$ and $\nabla f_h(x)=\nabla v(x+he_3)$, hence $\partial_3f_h^-(x)=\partial_3v^-(x+he_3)$. Therefore \eqref{eq:test} becomes
\begin{equation}\label{eq:test2}
 \int|\nabla f_h^-|^2\dd x=4\pi\int_A\big(\partial_3v^+(x-he_3)-\partial_3v^-(x+he_3)\big)\dd x .
\end{equation}

We integrate \eqref{eq:test2} over $h\in(0,H)$. The functions $v^\pm$ are continuous and belong to $W^{1,p}_{\rm loc}$, so they are absolutely continuous on almost every line parallel to $e_3$, with derivative $\partial_3v^\pm$ along the line \cite[Theorem~2.1.4]{Ziemer}. By Fubini's theorem, and since $v^\pm=0$ almost everywhere on $A$,
\[
 \int_0^H\!\!\int|\nabla f_h^-|^2\dd x\dd h=-4\pi\int_A\big(v^+(x-He_3)+v^-(x+He_3)\big)\dd x\le0 .
\]
Thus $\nabla f_h^-=0$ for almost every $h\in(0,H)$. For these $h$ the function $f_h^-$, which has compact support, vanishes identically. Since $f_h(x)$ is continuous in $h$, we conclude that $f_h\ge0$ for all $h>0$, which is the assertion.
\end{proof}

\begin{lemma}\label{lem:refl}
Let $A^*=\{(x',-z):(x',z)\in A\}$ be the reflection of $A$ in the plane $z=0$ and let $f=\chi_A-\chi_{A^*}$. Then
\begin{equation}\label{eq:refl}
 \iint\frac{f(x)f(y)}{|x-y|}\dd x\dd y\ \le\ 4\,(g_1M_{13}+g_2M_{23}) .
\end{equation}
Moreover, the following three statements are equivalent: $g_1=g_2=0$; $M_{13}=M_{23}=0$; $A=A^*$ up to a set of measure zero.
\end{lemma}

\begin{proof}
Fix $x'$. The function
\[
 z\mapsto\phi(x',z)+\tfrac12\kappa z^2-z\,(g_1x_1+g_2x_2)
\]
has the derivative $v(x',z)$, which is nondecreasing by Lemma~\ref{lem:mono}. So this function is convex. For almost every point $x=(x',z)$ of $A$ its derivative vanishes at $z$, and the function attains its minimum over the line there. Comparing with the value at $-z$ we obtain
\[
 \phi(x',-z)\ \ge\ \phi(x',z)-2z\,(g_1x_1+g_2x_2)\qquad\hbox{for almost every }x\in A .
\]
Integration over $A$ gives $\int_{A^*}\phi\dd x\ge\int_A\phi\dd x-2(g_1M_{13}+g_2M_{23})$. The sets $A$ and $A^*$ have the same Newtonian self-energy, so the left-hand side of \eqref{eq:refl} equals $2\int_A\phi\dd x-2\int_{A^*}\phi\dd x$. This proves \eqref{eq:refl}.

The left-hand side of \eqref{eq:refl} equals $(2\pi)^{-3}\int4\pi|\xi|^{-2}|\widehat f(\xi)|^2\dd\xi$; it is nonnegative and vanishes only if $f=0$ almost everywhere. Hence each of the conditions $g_1=g_2=0$ and $M_{13}=M_{23}=0$ implies that $A=A^*$ up to a null set. Conversely, let $A=A^*$ up to a null set. Then clearly $M_{13}=M_{23}=0$. Moreover $\partial_3\phi$ is odd in $z$, and \eqref{eq:first} at the points $(x',z)$ and $(x',-z)$ gives $g_1x_1+g_2x_2=0$ for almost every $x\in A$, that is, $g_1=g_2=0$.
\end{proof}

\begin{remark}\label{rem:ma}
For a connected Lipschitz domain $\OO$ with uniform strain, Lemma~\ref{lem:mono} and Lemma~\ref{lem:refl} are contained in the note of Ma~\cite{Ma}. There the monotonicity is derived from a blow-up analysis at the boundary, and it is used to show that every line parallel to $e_3$ meets $\OO$ in an interval or not at all; the reflection inequality is proved as above. That note also shows that an inclusion which is invariant under all rotations about an axis parallel to $e_3$ and whose closure does not meet this axis is the interior of the coincidence set of a Newtonian obstacle problem with a logarithmic obstacle. We give proofs of the two lemmas to keep the paper self-contained, and because for measurable sets the monotonicity requires a different argument; the proof of Lemma~\ref{lem:mono} by finite differences uses no property of the boundary. For measurable sets the conclusions about the set $A$ hold up to sets of measure zero only.
\end{remark}

\section{The inequality for equilibrium measures}\label{sec:cap}

\subsection{Preliminaries}

Let $n\ge3$ and $\Gamma(x)=|x|^{2-n}/((n-2)\omega_n)$, where $\omega_n$ is the area of the unit sphere, so that $-\Delta\Gamma=\delta_0$. For a signed measure $\lambda$ with compact support we write $U^\lambda=\Gamma*\lambda$ for its potential. A set is polar if it has capacity zero, and a property holds quasi everywhere if it holds outside a polar set. We use the following facts from classical potential theory. The references are to the book of Armitage and Gardiner~\cite{AG}, where potentials are formed with the kernel $|x-y|^{2-n}$, a constant multiple of $\Gamma$; see also~\cite{Landkof}.

\begin{itemize}
\item[(P1)] Let $K$ be a compact set of positive capacity. There is a positive measure $\lambda$ carried by $K$ whose potential $w=U^\lambda$ satisfies $0<w\le1$ in $\RR^n$ and $w=1$ quasi everywhere on $K$. The function $w$ is superharmonic in $\RR^n$, harmonic outside $K$, and tends to zero at infinity~\cite[Definition~5.4.1 and Theorem~5.7.3(i)]{AG}. It is called the equilibrium potential of $K$.
\item[(P2)] A positive measure with compact support whose potential is bounded does not charge polar Borel sets~\cite[Theorem~5.1.9]{AG}.
\item[(P3)] The measure $\lambda$ in (P1) is unique: if $\lambda'$ is a positive measure carried by $K$ whose potential is at most $1$ everywhere and equal to $1$ quasi everywhere on $K$, then $\lambda'=\lambda$. Indeed, $U^{\lambda'}\ge U^{\lambda}$ quasi everywhere on $K$, hence everywhere by the domination principle~\cite[Theorem~5.1.11]{AG}; in the same way $U^{\lambda}\ge U^{\lambda'}$, and the two measures coincide because their potentials do.
\item[(P4)] A nonnegative superharmonic function $u$ in $\RR^n$ that tends to zero at infinity is the potential of the positive measure $-\Delta u$. This follows from the Riesz decomposition theorem~\cite[Theorem~4.4.1]{AG}, since the greatest harmonic minorant of $u$ is nonnegative and tends to zero at infinity.
\item[(P5)] Let $D\subset\RR^n$ be open and connected, and let $Z$ be a polar set that is closed in $D$. Let $u$ be a lower semicontinuous function in $D\setminus Z$ with values in $(-\infty,+\infty]$, not identically $+\infty$, which is bounded below near every point of $Z$ and such that every point $x\in D\setminus Z$ has the following property: $u(x)$ is at least the mean value of $u$ over every sufficiently small sphere with center $x$. Then $u$ has a unique superharmonic extension to $D$, and the values of the extension on $Z$ are the lower limits of $u$~\cite[Theorem~5.2.1]{AG}. Moreover, if $D$ is any open set, a bounded harmonic function in $D\setminus Z$ has a harmonic extension to $D$~\cite[Corollary~5.2.3]{AG}.
\item[(P6)] Let $\sigma_1$ and $\sigma_2$ be signed measures with compact support such that the potentials of $|\sigma_1|$ and $|\sigma_2|$ are bounded. Then $\nabla U^{\sigma_1}$ and $\nabla U^{\sigma_2}$ belong to $L^2(\RR^n)$, and
\[
 \int U^{\sigma_1}\dd\sigma_2=\int_{\RR^n}\nabla U^{\sigma_1}\cdot\nabla U^{\sigma_2}\dd x .
\]
\end{itemize}

The identity (P6) is the classical expression of the mutual energy by the Dirichlet integral~\cite[Chapter~I]{Landkof}. For the convenience of the reader we include a proof. Let $\varrho_\epsilon$ be a nonnegative radial mollifier supported in the ball of radius $\epsilon$, and let $\sigma_i^\epsilon=\sigma_i*\varrho_\epsilon$. The functions $U^{\sigma_i^\epsilon}=U^{\sigma_i}*\varrho_\epsilon$ are smooth; at infinity they are $O(|x|^{2-n})$ and their gradients are $O(|x|^{1-n})$. An integration by parts therefore gives
\[
 \int\nabla U^{\sigma_1^\epsilon}\cdot\nabla U^{\sigma_2^\delta}\dd x=\int U^{\sigma_1^\epsilon}\,\sigma_2^\delta\dd x=\int\big(U^{\sigma_1}*\varrho_\epsilon*\varrho_\delta\big)\dd\sigma_2 .
\]
If $u$ is the potential of a positive measure, then $u*\varrho_\epsilon*\varrho_\delta\le u$, and $u*\varrho_\epsilon*\varrho_\delta\to u$ at every point as $\epsilon,\delta\to0$; both properties follow from the mean value inequality and the lower semicontinuity of superharmonic functions. We apply this to the potentials of the positive and the negative part of $\sigma_1$, which are bounded. By dominated convergence the right-hand side of the last formula tends to $\int U^{\sigma_1}\dd\sigma_2$ as $\epsilon,\delta\to0$. Taking $\sigma_1=\sigma_2=\sigma_i$ we see that the fields $\nabla U^{\sigma_i^\epsilon}$ form a Cauchy family in $L^2(\RR^n)$ as $\epsilon\to0$. Their limit is $\nabla U^{\sigma_i}$, because $U^{\sigma_i^\epsilon}\to U^{\sigma_i}$ in $L^1_{\rm loc}$. Passing to the limit on both sides of the formula we obtain (P6).

Let $K$, $\mu$ and $\Sigma$ be as in Theorem~\ref{thm:cap}, let $\lambda$ and $w$ be as in (P1), and let $C=\lambda(\RR^n)$. By (P3) the equilibrium measure of $K$, as defined in the introduction, exists and is unique, and it is $\mu=\lambda/C$. We translate $K$ so that the barycenter of $\mu$ is the origin, and put
\[
 M=\int x\otimes x\dd\lambda=C\,\Sigma .
\]
By (P1) and (P2) we have $w=1$ almost everywhere with respect to $\lambda$, hence $\iint\Gamma(x-y)\dd\lambda\dd\lambda=\int w\dd\lambda=C$. Multiplying \eqref{eq:capineq} by $C^2/((n-2)\omega_n)$ and inserting $\Sigma^{-1}=CM^{-1}$, we see that \eqref{eq:capineq} is equivalent to
\begin{equation}\label{eq:capineq2}
 \frac12\iint(x-y)^TM^{-1}(x-y)\,\Gamma(x-y)\dd\lambda(x)\dd\lambda(y)\ \le\ 2 .
\end{equation}

\subsection{Truncation}

For $0<t\le1$ let
\[
 w_t=\min(w,t),\qquad K_t=\{x:w(x)\ge t\},\qquad V(t)=|K_t|,\qquad \lambda_t=-\Delta w_t .
\]
The sets $K_t$ are bounded and decrease as $t$ increases; they need not be closed. For $t<1$ the set $\{w>t\}$ is open and not empty, so $V(t)>0$. Note that $w_1=w$ and $\lambda_1=\lambda$.

\begin{lemma}\label{lem:trunc}
Let $0<s<t\le1$.
\begin{itemize}
\item[\rm(i)] The distribution $\lambda_t$ is a positive measure with compact support, and $U^{\lambda_t}=w_t$.
\item[\rm(ii)] For every continuous function $f$ on $\RR^n$ whose distributional Laplacian is a locally bounded function,
\begin{equation}\label{eq:layer}
 \int f\dd\lambda_t-\int f\dd\lambda_s=-\int(w_t-w_s)\,\Delta f\dd x=-\int_s^t\!\!\int_{K_\tau}\Delta f\dd x\dd\tau .
\end{equation}
\item[\rm(iii)] The measure $\lambda_t$ has total mass $C$ and barycenter zero, and $w_t=t$ almost everywhere with respect to $\lambda_t$.
\item[\rm(iv)] The matrix $M(t)=\int x\otimes x\dd\lambda_t$ satisfies
\begin{equation}\label{eq:M}
 M(t)=M+2\Big(\int_t^1V(\tau)\dd\tau\Big)I .
\end{equation}
\end{itemize}
\end{lemma}

\begin{proof}
(i) The function $w_t$ is superharmonic, nonnegative, and tends to zero at infinity, so $w_t=U^{\lambda_t}$ with $\lambda_t\ge0$ by (P4). It coincides with the harmonic function $w$ in a neighbourhood of infinity, so $\lambda_t$ has compact support.

(ii) The function $w_t-w_s$ is bounded and vanishes outside the bounded set $K_s$. For smooth $f$ the first equality in \eqref{eq:layer} is the definition of $\lambda_t$ and $\lambda_s$. For $f$ as in the statement we apply it to the mollified functions $f*\varrho_\epsilon$, which converge to $f$ locally uniformly, while $\Delta(f*\varrho_\epsilon)=(\Delta f)*\varrho_\epsilon$ converges to $\Delta f$ in $L^1_{\rm loc}$. The second equality follows from $w_t-w_s=\int_s^t\chi_{K_\tau}\dd\tau$ and Fubini's theorem.

(iii) and (iv). The choices $f=1$, $f=x_i$ and $f=x_ix_j$ in \eqref{eq:layer}, with $t=1$, show that $\lambda_s$ has the total mass and the barycenter of $\lambda$ and that \eqref{eq:M} holds. The set $\{w>t\}$ is open, because $w$ is lower semicontinuous, and $w_t=t$ in this set. So $\lambda_t$ does not charge $\{w>t\}$, and $w_t=w$ almost everywhere with respect to $\lambda_t$. Since the kernel $\Gamma$ is symmetric, we obtain
\[
 \int w_t\dd\lambda_t=\int U^{\lambda}\dd\lambda_t=\int U^{\lambda_t}\dd\lambda=\int w_t\dd\lambda=tC ,
\]
because $w=1$ almost everywhere with respect to $\lambda$. As $w_t\le t$ and $\lambda_t$ has mass $C$, we conclude that $w_t=t$ almost everywhere with respect to $\lambda_t$.
\end{proof}

By \eqref{eq:M} the matrix $M(t)$ is Lipschitz continuous in $t$ on $[s,1]$ for every $s>0$, with $M'(t)=-2V(t)I$ for almost every $t$, and $M(t)\ge M>0$ in the sense of symmetric matrices. The layer formula \eqref{eq:layer} also shows that $t\mapsto\lambda_t$ is weakly continuous: the measures $\lambda_t$, $s\le t\le1$, have the same mass and are carried by one compact set, and $\int f\dd\lambda_t$ is continuous in $t$ for smooth $f$.

\subsection{First moments}

For fixed $t$ we consider the potentials $\zeta_j=U^{x_j\lambda_t}$ of the signed measures $x_j\lambda_t$, $j=1,\dots,n$, and the vector field $\zeta=(\zeta_1,\dots,\zeta_n)$. These measures have compact support, and the potentials of the measures $|x_j|\lambda_t$ are bounded by $(\sup_{\supp\lambda_t}|x|)\,w_t$; in particular the functions $\zeta_j$ are bounded. We define the symmetric matrices
\[
 B_{ij}(t)=\int x_i\zeta_j\dd\lambda_t=\int_{\RR^n}\nabla\zeta_i\cdot\nabla\zeta_j\dd x,\qquad
 P(t)=\frac12\int_{K_t}\big(\nabla\zeta+\nabla\zeta^T\big)\dd x ,
\]
and
\[
 A(t)=\frac12\iint(x-y)\otimes(x-y)\,\Gamma(x-y)\dd\lambda_t(x)\dd\lambda_t(y) .
\]
The two expressions for $B$ agree by (P6). Clearly $A(t)\ge0$ and $B(t)\ge0$. Expanding $(x-y)\otimes(x-y)$ and using that $U^{\lambda_t}=t$ almost everywhere with respect to $\lambda_t$, we find
\begin{equation}\label{eq:tM}
 A(t)=tM(t)-B(t),\qquad\hbox{hence}\qquad 0\le B(t)\le tM(t) .
\end{equation}

\begin{lemma}\label{lem:deriv}
The matrices $A$ and $B$ are Lipschitz continuous on $[s,1]$ for every $s>0$, and for almost every $t\in(0,1)$
\begin{equation}\label{eq:deriv}
 A'=-2tVI+4P,\qquad B'=M-4P .
\end{equation}
\end{lemma}

\begin{proof}
Let $R(r)=r\otimes r\,\Gamma(r)$ for $r\in\RR^n$ and $H_t=R*\lambda_t$, so that $A(t)=\frac12\int H_t\dd\lambda_t$. The matrix function $H_t$ is continuous: the part of the integral over $|x-y|<\epsilon$ is bounded by $\epsilon^2w_t\le\epsilon^2$, and the remaining part is continuous. The entries of $R$ are homogeneous of degree $4-n$, and a direct computation gives
\[
 \Delta R_{ij}=2\delta_{ij}\Gamma+2\,(r_i\partial_j\Gamma+r_j\partial_i\Gamma)
\]
in the sense of distributions on $\RR^n$, without a singular part at the origin. In particular $|\Delta R|\le c_n\Gamma$ with a constant $c_n$, and therefore $|\Delta H_t|\le c_nw_t\le c_n$. Convolution with $\lambda_t$ gives
\begin{equation}\label{eq:DeltaH}
 (\Delta H_t)_{ij}=2\delta_{ij}w_t+2\,(x_i\partial_jw_t+x_j\partial_iw_t)-2\,(\partial_j\zeta_i+\partial_i\zeta_j) .
\end{equation}

Let $s_0\le s<t\le1$. Since $R$ is even, $\int H_t\dd\lambda_s=\int H_s\dd\lambda_t$, and by \eqref{eq:layer}
\begin{equation}\label{eq:polar0}
 A(t)-A(s)=\frac12\int(H_t+H_s)\dd(\lambda_t-\lambda_s)=-\frac12\int(w_t-w_s)\,\Delta(H_t+H_s)\dd x .
\end{equation}
As $0\le w_t-w_s\le(t-s)\chi_{K_{s_0}}$, this shows that $|A(t)-A(s)|\le c_nV(s_0)(t-s)$. So $A$ is Lipschitz continuous on $[s_0,1]$, and so is $B=tM-A$.

Let $t\in(0,1)$ be a point of continuity of the monotone function $V$. For $s\uparrow t$ the quotients $(w_t-w_s)/(t-s)$ lie between $\chi_{K_t}$ and $\chi_{K_s}$, so they converge to $\chi_{K_t}$ in $L^1$. Since $\Delta(H_t+H_s)$ is bounded by $2c_n$, we may replace the quotient by $\chi_{K_t}$ in \eqref{eq:polar0} divided by $t-s$, with an error that tends to zero. Furthermore
\[
 \int_{K_t}\Delta H_s\dd x=\int\big(\Delta R*\chi_{K_t}\big)\dd\lambda_s\ \longrightarrow\ \int\big(\Delta R*\chi_{K_t}\big)\dd\lambda_t=\int_{K_t}\Delta H_t\dd x ,
\]
because $\Delta R*\chi_{K_t}$ is a continuous function and $\lambda_s\to\lambda_t$ weakly. Hence the left derivative of $A$ at $t$ is $-\int_{K_t}\Delta H_t\dd x$. On $K_t$ we have $w_t=t$, and therefore $\nabla w_t=0$ almost everywhere on $K_t$. By \eqref{eq:DeltaH} the left derivative equals $-2tVI+4P$. The Lipschitz function $A$ is differentiable almost everywhere, which proves the first formula in \eqref{eq:deriv}. The second one follows from $B=tM-A$ and $M'=-2VI$.
\end{proof}

\subsection{A monotone quantity and the proof of the inequality}

Let
\[
 F(t)=\tr\big(M(t)^{-1}B(t)\big)-(n-2)\,t,\qquad 0<t\le1 .
\]
By \eqref{eq:tM} at $t=1$ the left-hand side of \eqref{eq:capineq2} is $\tr(M^{-1}A(1))=n-\tr(M^{-1}B(1))=2-F(1)$. So \eqref{eq:capineq2} is the statement $F(1)\ge0$. By \eqref{eq:tM} we have $0\le\tr(M(t)^{-1}B(t))\le nt$, and therefore $F(t)\to0$ as $t\to0$. The function $F$ is Lipschitz continuous on $[s,1]$ for every $s>0$. It remains to show that $F'\ge0$ almost everywhere.

Fix $t$ such that \eqref{eq:deriv} and $M'=-2VI$ hold, and write $M=M(t)$, $V=V(t)$. Then
\begin{equation}\label{eq:Fprime}
 F'=\tr\big(M^{-1}(M-4P)\big)+2V\tr\big(M^{-2}B\big)-(n-2)=2-4D+2V\tr\big(M^{-2}B\big),
\end{equation}
where
\[
 D=\tr\big(M^{-1}P\big)=\int_{K_t}\dv\eta\dd x,\qquad \eta=M^{-1}\zeta .
\]
Let $\Lambda=\Gamma*\chi_{K_t}$, so that $-\Delta\Lambda=\chi_{K_t}$. The components of $\eta$ have square integrable gradients by (P6), and so do the components of $\nabla\Lambda$; all of them tend to zero at infinity, and
\begin{equation}\label{eq:three}
 \sum_k\int|\nabla\eta_k|^2\dd x=\tr\big(M^{-2}B\big),\qquad
 \sum_k\int\nabla\eta_k\cdot\nabla\partial_k\Lambda\dd x=-D,\qquad
 \sum_k\int|\nabla\partial_k\Lambda|^2\dd x=V .
\end{equation}
The first identity follows from the definition of $B$. For the second we integrate by parts and use $-\Delta\partial_k\Lambda=\partial_k\chi_{K_t}$; there is no contribution from infinity, because $\eta=O(|x|^{2-n})$ and $D^2\Lambda=O(|x|^{-n})$. The third is Plancherel's theorem: the sum is $\int|D^2\Lambda|^2\dd x=\int(\Delta\Lambda)^2\dd x$. Expanding the square and comparing with \eqref{eq:Fprime} we obtain
\begin{equation}\label{eq:square}
 F'(t)=2V\sum_k\int_{\RR^n}\Big|\nabla\Big(\eta_k+\frac1V\,\partial_k\Lambda\Big)\Big|^2\dd x\ \ge\ 0 .
\end{equation}
Hence $F(1)=\lim_{s\to0}(F(1)-F(s))=\int_0^1F'\dd t\ge0$. This proves \eqref{eq:capineq2} and with it the inequality \eqref{eq:capineq}. More precisely, we have shown that
\begin{equation}\label{eq:deficit}
 2-\frac12\iint(x-y)^TM^{-1}(x-y)\,\Gamma(x-y)\dd\lambda\dd\lambda
 =2\int_0^1V(t)\int_{\RR^n}\Big|\nabla\Big(M(t)^{-1}\zeta+\frac{\nabla\Lambda}{V(t)}\Big)\Big|^2\dd x\dd t ,
\end{equation}
where $\zeta$ and $\Lambda$ are the functions defined above for the level $t$.

\subsection{Ellipsoids}

Let $Q$ be a positive definite symmetric matrix and $E=\{x:x^TQ^{-1}x\le1\}$. The \emph{homoeoid measure} of $E$ is the probability measure
\[
 \mu_E=\frac{x\cdot\nu}{n|E|}\,\mathcal H^{n-1}\llcorner\partial E ,
\]
where $\nu$ denotes, in this section, the outer unit normal and not Poisson's ratio. The measure $\mu_E$ is the weak limit, as $\epsilon\to0$, of the normalized Lebesgue measure on the shell $(1+\epsilon)E\setminus E$. Consequently $\mu_E$ is the image of the normalized surface measure of the unit sphere under the linear map $Q^{1/2}$, and
\begin{equation}\label{eq:covE}
 \int x\dd\mu_E=0,\qquad \int x\otimes x\dd\mu_E=\frac1n\,Q .
\end{equation}
The following lemma is classical for $n=3$.

\begin{lemma}\label{lem:ellipsoid}
The equilibrium measure of $E$ is $\mu_E$. If $w$ is the equilibrium potential of $E$ and $0<t<1$, then $\{w\ge t\}$ is the ellipsoid $E_s=\{x:x^T(Q+sI)^{-1}x\le1\}$ for some $s>0$, and $t^{-1}\min(w,t)$ is the equilibrium potential of $E_s$.
\end{lemma}

\begin{proof}
For $x\notin E$ let $s(x)>0$ be the solution of $x^T(Q+sI)^{-1}x=1$, and let $s(x)=0$ for $x\in E$. Put
\[
 \gamma(s)=\int_s^\infty\det(Q+\tau I)^{-1/2}\dd\tau,\qquad W(x)=\frac{\gamma(s(x))}{\gamma(0)} .
\]
Implicit differentiation gives, with $R_s=(Q+sI)^{-1}$ and outside $E$,
\[
 \nabla s=\frac{2R_sx}{|R_sx|^2},\qquad |\nabla s|^2=\frac4{|R_sx|^2},\qquad \Delta s=\frac{2\tr R_s}{|R_sx|^2} .
\]
Since $\gamma''=-\frac12(\tr R_s)\gamma'$, the function $W$ is harmonic outside $E$. It is continuous, at most one, equal to one on $E$, and tends to zero at infinity. Therefore $W$ satisfies the mean value inequality at every point, so it is superharmonic, and by (P4) it is the potential of a positive measure, which is carried by $\partial E$. By (P3) $W$ is the equilibrium potential of $E$. Its level sets are the ellipsoids $E_s$, and $t^{-1}\min(W,t)$ has the same properties with respect to $E_s$ if $t=\gamma(s)/\gamma(0)$. The measure $-\Delta W$ is carried by $\partial E$ and has the density $|\nabla W|=|\gamma'(0)||\nabla s|/\gamma(0)$ with respect to the surface measure, where $\nabla W$ is the limit from outside. On $\partial E$ the outer normal is $\nu=Q^{-1}x/|Q^{-1}x|$, so $x\cdot\nu=1/|Q^{-1}x|=\frac12|\nabla s|$. Thus the density is a constant multiple of $x\cdot\nu$. Since $\int_{\partial E}x\cdot\nu\dd\mathcal H^{n-1}=n|E|$, the normalized measure is $\mu_E$.
\end{proof}

\subsection{The case of equality}

Suppose first that $\mu$ is the equilibrium measure of an ellipsoid $E=\{x:x^TQ^{-1}x\le1\}$; its center is the origin by our normalization, and $w$ is the equilibrium potential of $E$. By Lemma~\ref{lem:ellipsoid}, for every $t\in(0,1)$ the set $K_t$ is an ellipsoid $E_s$ and $\lambda_t=C\mu_{E_s}$. By \eqref{eq:covE} we have $M(t)=\frac Cn(Q+sI)$. On $\partial E_s$ the outer normal is $\nu=(Q+sI)^{-1}x\,(x\cdot\nu)$, and therefore
\[
 -\nabla\chi_{K_t}=\nu\,\mathcal H^{n-1}\llcorner\partial E_s=n|E_s|\,(Q+sI)^{-1}x\,\mu_{E_s}=V(t)\,M(t)^{-1}x\,\lambda_t .
\]
This says that the field $\eta+V^{-1}\nabla\Lambda$ in \eqref{eq:square} is harmonic in $\RR^n$. Its components have square integrable gradients and tend to zero at infinity, so it vanishes. Thus $F'=0$ for almost every $t$, and equality holds in \eqref{eq:capineq2}.

Conversely, suppose that equality holds in \eqref{eq:capineq}, that is, $F(1)=0$. Then $F'=0$ almost everywhere, and by \eqref{eq:square} we have $\eta=-V^{-1}\nabla\Lambda$ for almost every $t\in(0,1)$. We fix such a $t$ and apply the Laplacian:
\begin{equation}\label{eq:eqcase}
 \nabla\chi_{K_t}=-V(t)\,M(t)^{-1}x\,\lambda_t .
\end{equation}
Let $T=M(t)^{1/2}$, let $\widetilde\chi(y)=\chi_{K_t}(Ty)$, and let $\widetilde\lambda$ be the image of $\lambda_t$ under $x\mapsto T^{-1}x$. In the variable $y=T^{-1}x$ the identity \eqref{eq:eqcase} reads
\begin{equation}\label{eq:eqcase2}
 \nabla\widetilde\chi=-\frac{V(t)}{\det T}\;y\,\widetilde\lambda .
\end{equation}
Consequently $(y_i\partial_j-y_j\partial_i)\widetilde\chi=0$ for all $i,j$, so $\widetilde\chi$ is invariant under rotations, and $y\cdot\nabla\widetilde\chi\le0$. A rotation invariant characteristic function with nonpositive radial derivative is, up to a null set, the characteristic function of a ball $\{|y|\le\varrho\}$; here $0<\varrho<\infty$ because $0<V(t)<\infty$. Now \eqref{eq:eqcase2} shows that, away from the origin, $\widetilde\lambda$ is a constant multiple of the surface measure of the sphere $\{|y|=\varrho\}$. The measure $\widetilde\lambda$ has no atom at the origin, since the potential of $\lambda_t$ is bounded. Its total mass is $C$, and $\int|y|^2\dd\widetilde\lambda=\tr(M(t)^{-1}M(t))=n$, so $\varrho^2=n/C$. Returning to the variable $x$ we have shown that
\[
 \lambda_t=C\,\mu_{E(t)},\qquad E(t)=\big\{x:x^TM(t)^{-1}x\le n/C\big\},
\]
for almost every $t\in(0,1)$. Let $t\to1$ through such values. Then $\lambda_t\to\lambda$ weakly and $M(t)\to M$, hence $\mu_{E(t)}\to\mu_{E(1)}$ weakly. Therefore $\lambda=C\mu_{E(1)}$, and $\mu$ is the equilibrium measure of the ellipsoid $E(1)=\{x:x^T\Sigma^{-1}x\le n\}$ by Lemma~\ref{lem:ellipsoid}.

It remains to describe $K$ when $\mu=\mu_E$ for an ellipsoid $E$. The support of $\mu_E$ is $\partial E$, so $\partial E\subset K$. The sets $K$ and $E$ have the same equilibrium potential $w$, namely the multiple of the potential of $\mu$ whose supremum is one. It is less than one outside $E$, and $w=1$ quasi everywhere on $K$ by (P1), so $K\setminus E$ is polar. Conversely, let $\partial E\subset K$ and let $K\setminus E$ be polar. Let $\lambda_E$ be the measure of (P1) for the set $E$; by Lemma~\ref{lem:ellipsoid} it is a multiple of $\mu_E$. It is carried by $\partial E\subset K$, its potential is at most one, and this potential equals one on $E$, hence quasi everywhere on $K$. By (P3) $\lambda_E$ is the measure of (P1) for the set $K$, so $\mu_E$ is the equilibrium measure of $K$. This completes the proof of Theorem~\ref{thm:cap}.

\section{A compact set in five dimensions}\label{sec:five}

We return to a bounded measurable set $A\subset\RR^3$ with $|A|>0$ and centroid at the origin which satisfies the first equation \eqref{eq:first}, and to the matrix $M=\int_Ax\otimes x\dd x$ of Section~\ref{sec:two}. Let $q(r)=r^TM^{-1}r$ for $r\in\RR^3$ and
\begin{equation}\label{eq:J}
 J=\iint_{A\times A}q(x-y)\,\frac{3(x_3-y_3)^2-|x-y|^2}{|x-y|^5}\dd x\dd y .
\end{equation}
The kernel is homogeneous of degree $-1$, so the integral converges absolutely.

\begin{lemma}\label{lem:virial}
$\displaystyle\int_AM^{-1}x\cdot\nabla\sigma\dd x=\tfrac12J-2\kappa$.
\end{lemma}

\begin{proof}
We have $\nabla\psi(x)=\int_A(x-y)/|x-y|\dd y$. The second derivatives of the kernel $r/|r|$ are homogeneous of degree $-2$ and locally integrable, so
\[
 \nabla\sigma(x)=\partial_{33}\nabla\psi(x)=\int_A\Big(r\,\partial_{33}\frac1{|r|}+2e_3\,\partial_3\frac1{|r|}\Big)\Big|_{r=x-y}\dd y .
\]
We multiply by $M^{-1}x$ and integrate over $A$. The first term of the kernel is odd in $r$. Exchanging $x$ and $y$ we may therefore replace $M^{-1}x$ by $\frac12M^{-1}(x-y)$, and since $\partial_{33}|r|^{-1}=(3r_3^2-|r|^2)/|r|^5$ this term contributes $\frac12J$. The second term contributes
\[
 2\int_A(M^{-1}x)_3\,\partial_3\phi\dd x=2\int_A(M^{-1}x)_3\,(g\cdot x)\dd x=2g_3=-2\kappa
\]
by \eqref{eq:first} and the definition of $M$.
\end{proof}

\begin{proposition}\label{prop:lift}
Let $A$ satisfy the first equation \eqref{eq:first} with $g_1=g_2=0$. Then $J\ge0$. If $J=0$, then $A$ is an ellipsoid which is symmetric in the plane $z=0$.
\end{proposition}

\begin{proof}
By Lemma~\ref{lem:refl} the set $A$ coincides with its reflection $A^*$ up to a null set, so that $\phi$ is even in $z$ and $M_{13}=M_{23}=0$. Let $S$ be the support of the measure $\chi_A\dd x$; it is compact and symmetric in the plane $z=0$. The proof has five steps.

\smallskip\noindent\emph{Step 1: bounds for $\partial_3\phi$.}
Let $U=-\partial_3\phi$. This function is continuous and odd in $z$, it is harmonic outside $S$ and tends to zero at infinity, and $U=\kappa z$ on $S$ by \eqref{eq:first} and continuity. By Lemma~\ref{lem:mono} the function $\kappa z-U$ is nondecreasing in $z$, and it vanishes for $z=0$. Hence $U\le\kappa z$ for $z>0$. In the open set $\{z>0\}\setminus S$ the function $U$ is harmonic, with boundary values $0$ on $\{z=0\}$, $\kappa z\ge0$ on $S$, and limit $0$ at infinity. By the maximum principle
\begin{equation}\label{eq:Ubounds}
 0\le U\le\kappa z\qquad\hbox{for }z>0 .
\end{equation}

\smallskip\noindent\emph{Step 2: an equilibrium potential in $\RR^5$.}
We write the points of $\RR^5$ as $X=(x',y)$ with $x'\in\RR^2$ and $y\in\RR^3$, and put
\[
 K=\{X:(x',|y|)\in S\},\qquad Z=\{X:y=0\},\qquad w(X)=\frac{U(x',|y|)}{\kappa\,|y|}\quad\hbox{for }X\notin Z .
\]
The set $K$ is compact and has positive Lebesgue measure, so its capacity is positive. The plane $Z$ has dimension two and is therefore polar in $\RR^5$. For a smooth function $f(x',z)$ that is even in $z$ we have the identity
\begin{equation}\label{eq:lap35}
 \Delta_{\RR^3}\big(z\,f(x',z)\big)=z\,\big(\Delta_{\RR^5}\widehat f\,\big)(x',|z|),\qquad \widehat f(x',y)=f(x',|y|),
\end{equation}
because the Laplacian of $\RR^5$ acts on functions of $(x',|y|)$ as $\Delta_{x'}+\partial_\varrho^2+2\varrho^{-1}\partial_\varrho$ with $\varrho=|y|$. Applied to $f=U/(\kappa z)$ it shows that $w$ is harmonic in $\RR^5\setminus(K\cup Z)$. By \eqref{eq:Ubounds} we have $0\le w\le1$, and $w=1$ on $K\setminus Z$. Moreover $w$ is continuous in $\RR^5\setminus Z$, and $w(X)=O(|X|^{-3})$ at infinity. For $|y|\ge\frac12|X|$ this follows from $U=O(|x|^{-2})$. For $|y|<\frac12|X|$ we use that $U$ vanishes for $z=0$ and that $\partial_3U=O(|x|^{-3})$, which gives $|w(X)|\le\kappa^{-1}\sup\{|\partial_3U(x',\tau)|:0\le\tau\le|y|\}=O(|x'|^{-3})$, and $|x'|\ge\frac12|X|$ in this case.

We claim that $w$ is the equilibrium potential of $K$. In $\RR^5\setminus Z$ the function $w$ is continuous, it is harmonic outside $K$, and at the points of $K$ it attains its largest value $1$. So it satisfies the mean value inequality at every point, and it is superharmonic in $\RR^5\setminus Z$. By (P5) it extends to a superharmonic function in $\RR^5$, whose values on $Z$ are lower limits of the values of $w$. The extension still satisfies $0\le w\le1$ and tends to zero at infinity, and by (P4) it is the potential of the positive measure $\lambda=-\Delta w$. In the open set $\RR^5\setminus K$ the function $w$ is bounded and harmonic outside $Z$, so by (P5) its extension is harmonic there. Hence $\lambda$ is carried by the compact set $K$. Its potential is at most $1$, and it equals $1$ on $K\setminus Z$, that is, quasi everywhere on $K$. By (P3) the function $w$ is the equilibrium potential of $K$, and $\lambda$ is the measure of Section~\ref{sec:cap} for the set $K$.

\smallskip\noindent\emph{Step 3: the measure $\lambda$.}
For a function $F$ on $\RR^5$ let $\overline F(x',z)$ denote the mean value of $F(x',\cdot)$ over the sphere $\{|y|=|z|\}$. Let $F$ be smooth with compact support. Then $\overline F$ is smooth and even in $z$, and the mean value of $\Delta F$ is the Laplacian of the function $\overline F(x',|y|)$. Using polar coordinates in $y$, the identity \eqref{eq:lap35}, the oddness of $U$ and $z\overline F$ in $z$, and $\Delta U=4\pi\,\partial_3\chi_A$, we obtain
\begin{equation}\label{eq:lambda}
 \int F\dd\lambda=-\int_{\RR^5}w\,\Delta F\dd X=-\frac{2\pi}\kappa\int_{\RR^3}U\,\Delta(z\overline F)\dd x
 =\frac{8\pi^2}\kappa\int_A\partial_3\big(z\overline F\big)\dd x .
\end{equation}
Since $\lambda$ has compact support, \eqref{eq:lambda} also holds for smooth $F$ without compact support. We need it for a larger class: \emph{the formula \eqref{eq:lambda} holds for every continuous function $F$ on $\RR^5$ that is invariant under the rotations of $y$ and for which $z\overline F$ is continuously differentiable on $\RR^3$}. To see this, let $G=z\overline F$ and let $G_\epsilon$ be mollifications of $G$ with a radial kernel. The functions $G_\epsilon$ are smooth and odd in $z$, so $f_\epsilon(x',z)=\int_0^1\partial_3G_\epsilon(x',\tau z)\dd\tau$ is smooth and even in $z$, and $zf_\epsilon=G_\epsilon$. Then $F_\epsilon(X)=f_\epsilon(x',|y|)$ is smooth on $\RR^5$ and $\int F_\epsilon\dd\lambda=(8\pi^2/\kappa)\int_A\partial_3G_\epsilon\dd x$. As $\epsilon\to0$ we have $\partial_3G_\epsilon\to\partial_3G$ locally uniformly, hence $f_\epsilon\to\int_0^1\partial_3G(x',\tau z)\dd\tau=\overline F$ and $F_\epsilon\to F$ locally uniformly.

The choices $F=1$, $F=X_i$ and $F=X_iX_j$ in \eqref{eq:lambda} show that $\lambda$ has the total mass $8\pi^2|A|/\kappa$, the barycenter zero, and the matrix of second moments
\begin{equation}\label{eq:M5}
 M_5=\frac{8\pi^2}\kappa
 \begin{pmatrix}M''&0\\0&M_{33}I_3\end{pmatrix},\qquad\hbox{where}\qquad M=\begin{pmatrix}M''&0\\0&M_{33}\end{pmatrix};
\end{equation}
here we used that the mean value of $y_ay_b$ over the sphere $\{|y|=|z|\}$ is $\frac13\delta_{ab}z^2$. In particular $M_5$ is invertible, and Theorem~\ref{thm:cap} applies to $K$.

\smallskip\noindent\emph{Step 4: the pair integral.}
In $\RR^5$ we have $\Gamma(X)=1/(8\pi^2|X|^3)$. Let $\mathcal V=|\cdot|^{-1}*\lambda$. This function is invariant under the rotations of $y$. Since $|\nabla|X|^{-1}|=8\pi^2|X|\,\Gamma(X)$, the part of the integral defining $\nabla\mathcal V$ that comes from distances less than $\epsilon$ is bounded by $8\pi^2\epsilon\,w\le8\pi^2\epsilon$, and therefore $\mathcal V$ is continuously differentiable. As $\nabla|X|^{-1}=-X|X|^{-3}$, exchanging $X$ and $Y$ gives
\begin{equation}\label{eq:pair}
 \frac12\iint(X-Y)^TM_5^{-1}(X-Y)\,\Gamma(X-Y)\dd\lambda(X)\dd\lambda(Y)
 =-\frac1{8\pi^2}\int M_5^{-1}X\cdot\nabla\mathcal V\dd\lambda .
\end{equation}
We compute the right-hand side with \eqref{eq:lambda}, and for this we express $\mathcal V$ by the potentials of $A$. Since $\Delta|X|^{-1}=-2|X|^{-3}$ in $\RR^5$, we have $\Delta\mathcal V=-16\pi^2w$. Let $N(x)=z\,\mathcal V(x',(0,0,z))$ for $x\in\RR^3$. Applying \eqref{eq:lap35} to mollifications of $\mathcal V$ with a radial kernel and passing to the limit, we get $\Delta N=-16\pi^2U/\kappa$ in the sense of distributions; here we use that $w$ is continuous outside $Z$ and bounded. The function $(8\pi^2/\kappa)\,\partial_3\psi$ has the same Laplacian, because $\Delta\partial_3\psi=2\partial_3\phi=-2U$. Both functions are odd in $z$, and both are bounded: $\mathcal V$ is continuous and $O(|X|^{-1})$ at infinity, and $|\partial_3\psi|\le|A|$. Their difference is a bounded harmonic function on $\RR^3$ which is odd in $z$, so it vanishes:
\begin{equation}\label{eq:N}
 z\,\mathcal V(x',(0,0,z))=\frac{8\pi^2}{\kappa}\,\partial_3\psi(x',z) .
\end{equation}
Now let $F=M_5^{-1}X\cdot\nabla\mathcal V$. This function is continuous and invariant under the rotations of $y$. By \eqref{eq:M5} and \eqref{eq:N},
\[
 z\overline F=(M''^{-1}x')\cdot\nabla'\partial_3\psi+M_{33}^{-1}\big(z\sigma-\partial_3\psi\big),\qquad
 \partial_3\big(z\overline F\big)=M^{-1}x\cdot\nabla\sigma ,
\]
where $\nabla'$ is the gradient with respect to $x'$. Since $\psi$ has continuous third derivatives, $z\overline F$ is continuously differentiable, and \eqref{eq:lambda} applies to $F$. With \eqref{eq:pair} and Lemma~\ref{lem:virial} we arrive at
\[
 \frac12\iint(X-Y)^TM_5^{-1}(X-Y)\,\Gamma(X-Y)\dd\lambda\dd\lambda=-\frac1\kappa\int_AM^{-1}x\cdot\nabla\sigma\dd x=2-\frac{J}{2\kappa} .
\]
By Theorem~\ref{thm:cap} in the form \eqref{eq:capineq2} the left-hand side is at most $2$. Since $\kappa>0$, this proves $J\ge0$.

\smallskip\noindent\emph{Step 5: equality.}
Let $J=0$. Then equality holds in \eqref{eq:capineq2} for the set $K$, and by Theorem~\ref{thm:cap} the function $w$ is the equilibrium potential of a solid ellipsoid $E_5\subset\RR^5$ centered at the origin. Since $w$ is invariant under the rotations of $y$, so is $E_5=\{w=1\}$. Hence $E_5=\{X:(x',|y|)\in E\}$ for a solid ellipsoid $E\subset\RR^3$ which is centered at the origin and symmetric in the plane $z=0$. The potential of $E$ is a quadratic polynomial in $E$, so $E$ satisfies the first equation with $g_1=g_2=0$ and some $\kappa_E>0$, and Steps 1 and 2 applied to $E$ lead to the equilibrium potential of the same set $E_5$. Therefore
\[
 \frac{\partial_3\phi_A(x',z)}{\kappa}=\frac{\partial_3\phi_E(x',z)}{\kappa_E}\qquad\hbox{in }\RR^3 .
\]
Taking the Laplacian we see that $\chi_A/\kappa-\chi_E/\kappa_E$ does not depend on $z$. This function has compact support, so it vanishes almost everywhere. Hence $A=E$ up to a null set.
\end{proof}

\section{Chords and the load parameter}\label{sec:chords}

In this section $A\subset\RR^3$ is a bounded measurable set with $|A|>0$ and centroid at the origin, $M=\int_Ax\otimes x\dd x$ and $q(r)=r^TM^{-1}r$. For unit vectors $\theta$ we define
\begin{equation}\label{eq:d}
 d(\theta)=1-\frac12\,q(\theta)\int_0^\infty r\,|A\cap(A+r\theta)|\dd r .
\end{equation}
The function $d$ is even. It measures the deviation of $A$ from an ellipsoid in terms of the chords of $A$ in the direction $\theta$.

\begin{lemma}\label{lem:chord}
We have $0\le d(\theta)\le1$ for all $\theta$. For every ellipsoid $d=0$. If $d(\theta)=0$ for almost all $\theta$, then $A$ is an ellipsoid.
\end{lemma}

\begin{proof}
Clearly $d\le1$. Fix $\theta$. For almost every line $\ell$ with direction $\theta$ the set $I=A\cap\ell$ is measurable; we parametrize $\ell$ by arc length $s$ and regard $I$ as a subset of $\RR$ of length $|I|$. Lines with $|I|=0$ do not contribute to what follows. By Fubini's theorem the integral in \eqref{eq:d} is the integral over all these lines of
\begin{equation}\label{eq:line}
 \iint_{\{s,\tau\in I,\ \tau<s\}}(s-\tau)\dd\tau\dd s=2\int_Is\,\varrho(s)\dd s,\qquad
 \varrho(s)=|I\cap(-\infty,s)|-\tfrac12|I| .
\end{equation}
Let $L(x)=x^TM^{-1}\theta/q(\theta)$. On $\ell$ this function equals $s$ plus a constant. Since $\int_I\varrho\dd s=0$, we may replace $s$ in \eqref{eq:line} by $L-\overline L$, where $\overline L$ is the mean value of $L$ over $I$. Moreover $|\varrho(s)-\varrho(\tau)|\le|s-\tau|$, and therefore
\begin{equation}\label{eq:var}
 \int_I\varrho^2\dd s=\frac1{2|I|}\iint_{I\times I}|\varrho(s)-\varrho(\tau)|^2\dd s\dd\tau
 \le\frac1{2|I|}\iint_{I\times I}|s-\tau|^2\dd s\dd\tau=\int_I(L-\overline L)^2\dd s .
\end{equation}
Hence the expression \eqref{eq:line} is at most
\[
 \int_I(L-\overline L)^2\dd s+\int_I\varrho^2\dd s\le2\int_I(L-\overline L)^2\dd s\le2\int_IL^2\dd s .
\]
Integration over all lines with direction $\theta$ gives
\[
 \int_0^\infty r\,|A\cap(A+r\theta)|\dd r\le2\int_AL^2\dd x=\frac{2}{q(\theta)} ,
\]
that is, $d(\theta)\ge0$.

If $A$ is an ellipsoid, then $A=\{x:x^TM^{-1}x\le\varrho_0^2\}$ for some $\varrho_0$, up to a null set. The chords of $A$ with direction $\theta$ are intervals whose midpoints lie in the plane $L=0$. For such an interval $\overline L=0$ and $\varrho=L$ on $I$, so equality holds in all estimates, and $d(\theta)=0$.

Conversely, let $d(\theta)=0$. Then for almost every line with direction $\theta$ we have $\overline L=0$ and equality in \eqref{eq:var}. Equality in \eqref{eq:var} means that $|I\cap(\tau,s)|=s-\tau$ for almost all $\tau<s$ in $I$, so $I$ is an interval up to a null set, and $\overline L=0$ means that its midpoint lies in the plane $L=0$. Thus $A$ is invariant, up to a null set, under the affine reflection $x\mapsto x-2L(x)\theta$. Suppose that this holds for almost all $\theta$. A linear change of variables turns $M$ into a multiple of the identity matrix; it preserves null sets of directions, and afterwards $L(x)=x\cdot\theta$. So $\chi_A$ is invariant under the orthogonal reflections in almost all planes through the origin. Since the reflected function depends continuously in $L^1$ on the plane, this holds for all planes, and $\chi_A$ coincides almost everywhere with a function of $|x|$. Almost every line meets $A$ in an interval, up to null sets, whose midpoint is the point of the line closest to the origin. Applying this to lines at distances tending to zero, we see that the set of radii $|x|$, $x\in A$, is an interval starting at zero, up to a null set. So $A$ is a ball in the new variables, and an ellipsoid in the original ones.
\end{proof}

\begin{lemma}\label{lem:load}
For every $A$ as above, with $J$ defined by \eqref{eq:J},
\begin{equation}\label{eq:Jd}
 \frac12J=\int_{S^2}(1-3\theta_3^2)\,d(\theta)\dd\theta .
\end{equation}
If $A$ satisfies the first equation \eqref{eq:first} and the second equation with parameter $c$, then
\begin{equation}\label{eq:loadid}
 c\int_{S^2}d(\theta)\dd\theta=\frac12J .
\end{equation}
\end{lemma}

\begin{proof}
For a bounded measurable function $m$ on $S^2$, polar coordinates in $r=x-y$ give
\begin{equation}\label{eq:polar}
 \iint_{A\times A}\frac{q(x-y)}{|x-y|^3}\,m\Big(\frac{x-y}{|x-y|}\Big)\dd x\dd y
 =\int_{S^2}m(\theta)\,q(\theta)\int_0^\infty r\,|A\cap(A+r\theta)|\dd r\dd\theta=2\int_{S^2}m\,(1-d)\dd\theta .
\end{equation}
With $m(\theta)=3\theta_3^2-1$, whose integral over the sphere vanishes, this is \eqref{eq:Jd}.

Now let $A$ satisfy both equations. As in the proof of Lemma~\ref{lem:virial}, and by \eqref{eq:polar} with $m=1$,
\begin{equation}\label{eq:virphi}
 \int_AM^{-1}x\cdot\nabla\phi\dd x=-\frac12\iint_{A\times A}\frac{q(x-y)}{|x-y|^3}\dd x\dd y=-4\pi+\int_{S^2}d\dd\theta .
\end{equation}
The function $\sigma-c\phi-p$ belongs to $W^{2,p'}_{\rm loc}$ for all $p'<\infty$ and vanishes almost everywhere on $A$. Applying the property of Sobolev functions quoted in Section~\ref{sec:two} twice, we see that its first and second derivatives vanish almost everywhere on $A$. In particular $\nabla\sigma=c\nabla\phi+\nabla p$ almost everywhere on $A$, and the constant $\Delta p$ equals $\Delta\sigma-c\Delta\phi=2\partial_{33}\phi+4\pi c=-2\kappa+4\pi c$ there. Since the centroid of $A$ is the origin, $\int_AM^{-1}x\cdot\nabla p\dd x=\tr(M^{-1}MD^2p)=\Delta p$. Together with Lemma~\ref{lem:virial} and \eqref{eq:virphi} this gives
\[
 \frac12J-2\kappa=c\Big(-4\pi+\int_{S^2}d\dd\theta\Big)-2\kappa+4\pi c ,
\]
which is \eqref{eq:loadid}.
\end{proof}

\begin{proof}[Proof of Theorem~\ref{thm:sets}]
Suppose that $A$ is not an ellipsoid. By Lemma~\ref{lem:chord} the function $d$ is nonnegative and positive on a set of positive measure. Since $-2<1-3\theta_3^2<1$ for almost all $\theta$, the identities \eqref{eq:Jd} and \eqref{eq:loadid} give
\[
 -2\int_{S^2}d\dd\theta<c\int_{S^2}d\dd\theta<\int_{S^2}d\dd\theta ,
\]
that is, $-2<c<1$. This proves (a).

Under the hypotheses of (b), Lemma~\ref{lem:refl} shows that $g_1=g_2=0$ and that $A$ is symmetric in the plane $z=0$ up to a null set. By Proposition~\ref{prop:lift} we have $J\ge0$. If $c<0$, then \eqref{eq:loadid} gives $\int_{S^2}d\dd\theta\le0$, so $d=0$ almost everywhere, and $A$ is an ellipsoid by Lemma~\ref{lem:chord}. If $c=0$, then $J=0$ by \eqref{eq:loadid}, and $A$ is an ellipsoid by Proposition~\ref{prop:lift}.
\end{proof}

As explained after the statement of Theorem~\ref{thm:sets}, this also proves Theorem~\ref{thm:main}.

\section{Remarks and open cases}\label{sec:remarks}

\subsection{The first equation alone}
The second equation was used only in the identity \eqref{eq:loadid}. Let $A$ satisfy the first equation \eqref{eq:first} with $g_1=g_2=0$, and suppose that $A$ is not an ellipsoid. Then $J>0$ by Proposition~\ref{prop:lift}, $\int_{S^2}d\dd\theta>0$ by Lemma~\ref{lem:chord}, and $\frac12J<\int_{S^2}d\dd\theta$ by \eqref{eq:Jd}. Hence
\[
 c_A=\frac{J}{2\int_{S^2}d\dd\theta}\in(0,1) ,
\]
and by \eqref{eq:loadid} this is the only value of $c$ for which $A$ can satisfy the second equation. Such sets exist: Liu~\cite[Section~3(d)]{Liu} constructed a smooth bounded domain, different from an ellipsoid, in which the derivative of the Newtonian potential in one direction is affine, as the coincidence set of an obstacle problem; see also \cite[Theorem~3C]{Qian} and \cite{Ma} for bodies of revolution of this kind, whose closure does not meet the axis. In the terms of Theorem~\ref{thm:sets}(b) the first equation alone confines the parameter $c$ of a nonellipsoidal inclusion that does not rotate to the interval $(0,1)$; whether the second equation can hold with $c=c_A$ is the open question for $0<c<1$.

\subsection{The range \texorpdfstring{$0<c<1$}{0 < c < 1}}
For a sequence of exceptional values of $c$ in this range the problem linearized at a ball has nontrivial solutions. Let the boundary of the unit ball be displaced in the normal direction by a small multiple of $h_k(x)=\operatorname{Re}(x_1+ix_2)^k$ with $k\ge3$. In the ball the first variations of $\phi$ and $\sigma$ are
\[
 \frac{4\pi}{2k+1}\,h_k\qquad\hbox{and}\qquad\frac{4\pi}{2k+1}\cdot\frac{2}{2k+3}\,h_k .
\]
The first one does not depend on $z$, so both equations in \eqref{eq:two} hold to first order if $c=2/(2k+3)$. These values accumulate at $c=0$, and the perturbations are symmetric in the plane $z=0$, so they are not excluded by the hypothesis of Theorem~\ref{thm:main}(b). Zhang and Cui~\cite{ZC} showed that sufficiently small smooth perturbations of spheroids with axis $e_3$ are nevertheless rigid, also at the exceptional values of $c$. Bodies of revolution that meet their axis are also understood: if $\OO$ is a Lipschitz domain which is invariant under all rotations about a line parallel to $e_3$ and whose closure meets this line, then the first equation alone implies that $\OO$ is a spheroid, for every $c$; see the proof of \cite[Corollary~3B]{Qian}. We are not aware of a global result in the range $0<c<1$ without a symmetry assumption of this kind, even for convex inclusions.

\subsection{Inclusions that rotate}
An ellipsoid none of whose principal directions is $e_3$ has uniform strain for every transformation strain, and by Lemma~\ref{lem:refl} it satisfies the first equation with $(g_1,g_2)\ne0$; such an inclusion rotates. For data of this kind the symmetry of Lemma~\ref{lem:refl} is lost, and with it the equilibrium potential in $\RR^5$ of Section~\ref{sec:five}. The identities of Lemma~\ref{lem:load} remain valid, and $J=0$ for every ellipsoid, but we have no substitute for Proposition~\ref{prop:lift}. The statements of Lemma~\ref{lem:mono} and of Ma~\cite{Ma} on the lines parallel to $e_3$ do hold for inclusions that rotate. Whether every inclusion with uniform strain that rotates must be an ellipsoid when $-2<c\le0$ is open.

\section*{Declaration on the use of generative AI}

The results of this paper were obtained in a research project in which generative AI systems carried out most of the mathematical work, under the direction of the author. The inequality of Theorem~\ref{thm:cap} with its proof, the construction of Section~\ref{sec:five}, the proof of Lemma~\ref{lem:mono} and the formulation with the integral $J$ were produced by Claude (Anthropic; models Claude Opus~5.6 and Claude Fable~5.2, used through Claude Code). The function $d$ of Section~\ref{sec:chords}, the resulting formula for $c$ with the short proof of part~(a) of Theorem~\ref{thm:main}, and the proof of Lemma~\ref{lem:deriv} by polarization together with the identity \eqref{eq:square} are due to Codex (OpenAI; a model of the GPT-6 family), which also checked the other proofs independently. Antigravity (Google) was used for a further independent check of the proofs, and ChatGPT (OpenAI) for planning the work and for reviewing reports. The AI systems also searched the literature and wrote the text. The proofs have not been verified with a proof assistant.

\end{document}